\documentclass{amsart}
\usepackage{amsmath,amsthm}
\usepackage{amsfonts,amssymb}
\usepackage{accents}
\usepackage{enumerate}
\usepackage{accents,color}
\usepackage{graphicx}
\usepackage{comment}

\newcommand{\lvt}{\left|\kern-1.35pt\left|\kern-1.3pt\left|}
\newcommand{\rvt}{\right|\kern-1.3pt\right|\kern-1.35pt\right|}

\newtheorem{thm}{Theorem}[section]

\newtheorem{lem}[thm]{Lemma}

\usepackage{bm}      

\theoremstyle{remark}

 \def\ve{{\varepsilon}}

 \def\d{\mathrm{d}}
 \def\e{\mathrm{e}}
 \def\i{\mathrm{i}}

 \def\sD{{\mathsf D}}
 
 \def\sH{{\mathsf H}}

 \def\sT{{\mathsf T}}

 \def\fD{{\mathfrak D}}

 \def\a{{\alpha}}

 \def\t{{\theta}}

 \def\s{\sigma}

 \def\ve{{\varepsilon}}

 \def\jb{{\mathbf j}}
 
 \def\kb{{\mathbf k}}

 \def\tb{{\mathbf t}}

 \def\xb{{\mathbf x}}

 \def\CP{{\mathcal P}}
 \def\CS{{\mathcal S}}

 \def\CA{{\mathcal A}}

 \def\CC{{\mathbb C}}
 \def\HH{{\mathbb H}}
 \def\JJ{{\mathbb J}}
 
 \def\NN{{\mathbb N}}

 \def\RR{{\mathbb R}}
 \def\SS{{\mathbb S}}

 \def\ZZ{{\mathbb Z}}

\def\lla{\langle{\kern-2.5pt}\langle}      
\def\rra{\rangle{\kern-2.5pt}\rangle}

\def\f{\frac}

\graphicspath{{./}}
\begin{document}
 
\title 
{Fourier series on the fundamental domain of the $\CA_d$ lattice}
\author{Yuan~Xu}
\address{Department of Mathematics, University of Oregon, Eugene, OR 97403--1222, USA}
\email{yuan@uoregon.edu}
\thanks{The author was partially supported by Simons Foundation Grant \#849676}
\date{\today}

\begin{abstract}
Summability of Fourier series on the fundamental domain $\Omega_d$ of the $d$-dimensional lattice of 
type $\CA_d$ is studied, where $\Omega_2$ is the regular hexagon and $\Omega_3$ is the rhombic dodecahedron. 
While the Ces\`aro $(C,2)$ means of hexagonal series are nonnegative, no $(C,\delta)$ means of any 
order are nonnegative for $\CA_d$ series for $d \ge 3$, although the $(C,\delta)$ means converge
for every $\delta >0$. 
The Abel mean is also nonnegative for $d =2$ but not for $d \ge 3$. A closed-form expression for 
the Poisson kernel is derived for all $d$, which is, however, substantially more involved than a neat 
formula for $d =2$. 
\end{abstract}

\maketitle
\section{Introduction}
\setcounter{equation}{0}

If $\Omega$ is a bounded measurable fundamental domain that tiles $\RR^d$ by translation of a 
lattice $L$, then the set of exponentials 
$\e^{2 \pi \i \xb \cdot \a}$ with $\a$ belonging to the dual lattice $L^\perp$ are orthogonal with respect
 to the inner 
product defined on $\Omega$ \cite{F}. This makes it possible to study Fourier series on the fundamental 
domain $\Omega$ of the lattice $L$, called the spectral set, with periodicity defined by the lattice translation. 
We consider Fourier series in this setting with the $\CA_d$ root lattice, which is highly symmetric and whose
fundamental domain is a regular hexagon when $d = 2$ and a rhombic dodecahedron for $d = 3$.

Fourier analysis on the fundamental domain of the $\CA_d$ lattice has been studied in \cite{LSX} for 
$d = 2$ and in \cite{LX} for $d > 2$. While the emphasis is on the discrete Fourier transform, interpolation, 
and cubature rules, a closed-form formula for the analog of the Dirichlet kernel $D_n$ was given in \cite{LSX} 
as a difference $D_n = \Theta_{n+1} - \Theta_n$, where
$$
  \Theta_n(\tb) = \prod_{j=1}^{d+1} \frac{\sin (n \pi t_j)}{\sin (\pi t_j)}, \quad \quad t_1+\cdots + t_{d+1} =0,
$$
which makes it possible to study the summability of Fourier series. For $d = 2$, the Fourier series on the 
hexagonal domain was studied in \cite{X10}, which includes the Abel and Ces\`aro $(C,\delta)$ summability 
of the series, as well as approximation by trigonometric polynomials on the hexagon. In particular, a 
closed-form formula for the Poisson kernel on the hexagon was derived, which shows that the Abel 
means are nonnegative and summable. Furthermore, the kernel of the $(C,2)$ means on the hexagon
admits a closed-form expression as a sum of squares and is therefore nonnegative. The latter is 
sufficient for summability, but the index $\delta =2$ is not optimal, 
and the hexagonal $(C,1)$ means were shown to be summable in \cite{X10}. These results have been 
extended to quantitative results, such as rates of convergence, and applied in \cite{G1, G2, G3, PSS} and 
references therein.  

The purpose of this paper is to study the Fourier series associated with the $\CA_d$ lattice for $d > 2$. 
Together with the nonnegativity of the Poisson kernel and the $(C,1)$ means, which are the classical 
Fej\`er means, of the Fourier series in one variable, the nonnegativity of the Abel and $(C,2)$ kernels
for $\CA_2$ in \cite{X10} supports the speculation that the Abel means and $(C,d)$ means of the 
Fourier series associated with the $\CA_d$ lattice are nonnegative for all $d \ge 1$. It turns out, 
however, that neither Abel means nor Ces\`aro means of any positive order are nonnegative for 
$d \ge 3$, as we shall demonstrate. This is somewhat surprising. As a comparison, for Fourier 
series that have partial sums taken over indices in the $\ell^1$ ball, we know \cite{BX} that 
the $(C, 2d-1)$ means are nonnegative for all $d \ge 2$.

We will also show that the Ces\`aro means on the fundamental domain of $\CA_d$ are summable for
$\delta > 0$ for all $d \ge 2$, which is new even for $d = 2$. For the Abel summability, we will derive 
a closed-form formula for the Poisson kernel, which serves as the generating function of the partial sum 
operators. In contrast to the case of $d =2$, this formula is much more involved. 

The paper is organized as follows. We provide the setup of Fourier series for the $\CA_d$ lattice in the
next section. The $(C,\delta)$ means are studied in the third section, and the Abel means and Poisson
kernels are discussed in the fourth section. 

Throughout this paper, we denote by $c_d$, $c_p$, $c_{d,\delta}$ etc. the positive constants 
depending only on the parameters indicated in the subscript; their values could change from line
to line. 

\section{Fourier series associated with the $\CA_d$ lattice}
\setcounter{equation}{0}

For the $\CA_d$ lattice, it is convenient to use the homogeneous coordinates satisfying 
$t_1+ \cdots + t_{d+1} = 0$ , and we identify $\RR^d$ with $\RR_\sH^{d+1}$ defined by 
$$
   \RR_\sH^{d+1} = \big \{ (t_1,\ldots, t_{d+1}) \in \RR^{d+1}: t_1+\ldots + t_{d+1} = 0\big \}. 
$$
In homogeneous coordinates, the fundamental domain $\Omega_d$ is given by 
$$
   \Omega_d =\big \{\tb \in \RR_\sH^{d+1}: -1 < t_i - t_j \le 1, \quad 1 \le i < j \le d+1\big\},
$$
For $d=2$, $\Omega_2$ is a regular hexagon. For $d =3$, the domain $\Omega_3$ is a 
rhombic dodecahedron; see \cite{LX} for their figures with defining coordinates. The lattice points 
of $\CA_d$ consist of 
$\ZZ_\sH^{d+1} = \RR_\sH^{d+1} \cap \ZZ^{d+1}$. As mentioned in the introduction, the exponential 
functions $\e^{2 \pi \i \a\cdot \tb}$ with $\a$ belonging to the dual lattice form an orthogonal basis on 
$\Omega_d$. To describe the dual lattice explicitly, we introduce the notation
$$
  \HH = \left\{\kb \in \ZZ_H^{d+1}: k_1 \equiv \cdots \equiv k_{d+1} \mod (d+1) \right\}.
$$
It is shown in \cite{X10} that the dual lattice is given by 
$$
    \big(\ZZ_\sH^{d+1}\big)^\perp = \left \{ \frac{\kb}{d+1}: \kb \in \HH \right\}. 
$$

A function $f: \RR_\sH^{d+1} \mapsto \CC$ is called $\sH$-periodic if it is periodic with respect to 
the $\CA_d$ lattice; that is, it satisfies $f(\tb) = f (\tb+ \jb)$ for all $\jb \in \ZZ_\sH^{d+1}$. Let 
$$
    \phi_\jb (\tb) = \e^{\i \frac{2\pi}{d+1} \jb \cdot \tb}, \qquad \jb \in \HH, \quad \tb \in \RR_\sH^{d+1}. 
$$ 
For $\jb\in \HH$ and $\kb \in \ZZ_\sH^{d+1}$, 
$\jb \cdot \kb = k_1 (j_1-j_{d+1}) + \cdots + k_d (j_d - j_{d+1}) \in (d+1)\ZZ$. Hence, 
$\phi_\jb(\tb+\kb) = \phi_\jb(\tb)$, so these exponential functions are $\sH$-periodic. 
Moreover, let $\d \mu$ be the Euclidean surface measure, which satisfies 
$d\mu(\mathbf t)=\sqrt{d+1}\,du_1\cdots du_d$ on the projection of the fundamental domain 
onto its first $d$ coordinates using $u_{d+1} = - u_1-\cdots - u_d$, and let $\d \nu$ be the 
normalized measure defined by 
$$
  \d \nu(\tb) = \frac{\d \mu(\tb)}{\sqrt{d+1}}, \qquad \nu(\Omega_d) = 1. 
$$
Then the exponential functions $\phi_\jb$ are orthonormal,
$$
    \int_{\Omega_d} \phi_\jb(\tb)\overline{\phi_{\kb}(\tb)}\d  \nu(\tb) = \delta_{\kb,\jb},
$$
Moreover, $\{\phi_\jb: \jb \in \HH\}$ consists of an orthonormal
basis in $L^2(\Omega_d)$. In particular, an $\sH$-periodic function $f \in L^2(\Omega_d)$ can be 
expanded into a Fourier series
\begin{equation} \label{eq:Fourier_series}
f(\tb) = \sum_{\jb \in \HH} \hat f_{\jb} \phi_\jb(\tb), \qquad \hat f_{\jb}:=  \int_{\Omega_d}
    f(\tb) \overline{\phi_\jb(\tb)} \d \nu (\tb)
\end{equation}
that convergest to $f$ in $L^2(\Omega_d)$. 
Let $*_\sH$ denote the convolution of $\sH$-periodic functions on $\Omega_d$ defined by 
$$
  f *_\sH g(\tb) =   \int_{\Omega_d}  f(\mathbf s) g(\tb - \mathbf s) \d \nu(\mathbf s).
$$
The partial sums of the Fourier series \eqref{eq:Fourier_series} are defined by taking indices of the
dual lattice within $n \Omega_d$. Let $\HH_0 = \{0\}$ and, for $n \in \NN$, 
$$
  \HH_n:= \left\{\kb \in \HH:  \frac{\kb}{n(d+1)} \in \overline{\Omega_d}\right\} =  \big(\ZZ_\sH^{d+1}\big)^\perp
   \cap \, n  \overline{\Omega_d}. 
$$ 
Then the $n$-th partial sum $S_n f$ of the Fourier series is defined by 
$$
  S_n f(\tb) = \sum_{\jb \in \HH_n} \hat f_\jb \phi_{\jb}(\tb) =  (f *_\sH D_n^\sH) (\tb),
$$
where $D_n^\sH$ is the kernel of the partial sum, 
\begin{equation} \label{eq:Dn}
   D_n^\sH  (\tb) = \sum_{\jb \in \HH_n}  \phi_{\jb}(\tb) =  \sum_{\jb \in \HH_n}  \e^{\i \frac{2\pi}{d+1} \jb \cdot \tb}. 
\end{equation}
In this context, the partial sum $S_n f$ is related to the summability of Fourier sums taken over indices 
in a polyhedron as considered in \cite{Pod, Trav}. The symmetry of the domain makes it akin to the $\ell^1$ 
Fourier sums taken over indices in the $\ell^1$ ball \cite{BX}.  

As shown in \cite[Theorem 3.13]{LX}, the kernel $D_n^\sH$ satisfies a closed-form formula, which gives an analog of the classical Dirichlet kernel for the ordinary Fourier series in one variable.
 
\begin{thm} 
Let $d \ge 2$. For $n \ge 0$ and $\tb \in \RR_\sH^{d+1}$, 
\begin{equation} \label{eq:Dn=T-T}
  D_n^\sH(\tb) = \Theta_{n+1}(\tb) - \Theta_n(\tb), \quad\hbox{where} \quad \Theta_n(\tb) = \prod_{j=1}^{d+1} \frac{\sin(n \pi t_j)}{\sin (\pi t_j)}. 
\end{equation}
\end{thm} 

We consider two types of summability of Fourier series of the $\CA_d$ lattice. The first is the Abel 
summation, defined by the Poisson integral 
\begin{equation} \label{eq:PossionInt}
  \CP_{r,d} f(\tb) = \sum_{n=0}^\infty \sum_{\jb \in \JJ_n} \hat f_{\jb} \phi_\jb(\tb) r^n 
        = (f *_\sH P_d(r))(\tb)
\end{equation}
where $\JJ_0 = \{0\}$ and $\JJ_n := \HH_n \setminus \HH_{n-1}$ and $P_d(r; \cdot)$ 
is the Poisson kernel defined by 
$$
   P_d(r; \tb) = \sum_{n=0}^\infty \sum_{\jb \in \JJ_n} \phi_\jb(\tb) r^n, \qquad 0 \le r < 1. 
$$
By the definition of $\JJ_n$ and $\Theta_n$, the sum over $\JJ_n$ in the Poisson kernel is equal to
$D_n^\sH (\tb) - D_{n-1}^\sH (\tb)$, from which and \eqref{eq:Dn=T-T} it follows that
\begin{equation} \label{eq:Possion_ker}
   P_d(r; \tb) =(1-r) \sum_{n=0}^\infty D_n^\sH (\tb) r^n = (1-r)^2 \sum_{n=0}^\infty \Theta_{n+1}(\tb) r^n.
\end{equation}

For $d =1$, the Poisson kernel of the classical Fourier series satisfies a closed-form formula,
$$
  P_1(r; t) := \sum_{n= -\infty}^\infty \e^{\i n t} r^{|n| } 
    = \frac{1-r^2} {q(r; t)}.
$$
where we adopt the notation that will be used throughout this paper,
$$
 q(r; \t) := 1-2 r \cos \t + r^2, \quad \t \in [0, 2 \pi]. 
$$
For $d =2$, the Poisson kernel for the hexagonal Fourier series also has a closed-form
formula, as shown in  \cite{X10}: for $\tb = (t_1,t_2,t_3) \in \RR_\HH^3$, 
\begin{align} \label{eq:d2Poisson}
  P_2(r; \tb) =   \frac{(1-r)^3(1- r^3)}{q(r; 2 \pi t_1)q(r; 2 \pi t_2)q(r; 2 \pi t_3)}
   & +  \frac{r(1- r)^2}{q(r; 2\pi t_1)q(r; 2\pi t_2)} \\
   +  \frac{r(1- r)^2}{q(r; 2\pi t_2)q(r; 2\pi t_3)} & +  \frac{r(1- r)^2}{q(r; 2\pi t_3)q(r; 2\pi t_1)}.  \notag
\end{align}
It follows, in particular, that $P_2(r; \tb)$ is nonnegative. Moreover, it leads to the conclusion,
by a simple verification, that $\CP_{r,2} f$ converges to continuous $f$ uniformly when $r \to 1-$. 
We note that the setup in \cite{X10} is parametrized differently, where the hexagon domain is defined 
as $\Omega = \{(s_1, s_2, s_3) \in \RR_\sH^3: -1 \le  s_1, s_2, -s_3 < 1\}$, and the formula 
\eqref{eq:d2Poisson} differs from the one given in Proposition 3.1 of \cite{X10} by an affine change
of variables $t_1 = \frac{s_1-s_2}3$, $t_2 = \frac{s_2-s_3}3$, $t_3 = \frac{s_3-s_1}3$. 

The second summability method we consider is Ces\`aro summation of the Fourier series 
associated with the $\CA_d$ lattice. For $\delta > 0$, the $(C,\delta)$ means are defined by 
$$
S_n^\delta f =\frac1{A_n^\delta} \sum_{j=0}^{n}A_{n-j}^{\delta-1} S_j f = f*_\sH K_n^\delta, \qquad  A_n^\beta=\binom{n+\beta}{n},
$$
where the kernel $K_n^\delta$ is given by 
\begin{equation} \label{eq:CesarK}
K_n^\delta(\tb) =\frac1{A_n^\delta} \sum_{j=0}^{n}A_{n-j}^{\delta-1} D_j^\sH(\tb). 
\end{equation}
If $\delta =1$, it follows from \eqref{eq:Dn=T-T} and $\Theta_0(\tb) = 0$, that 
$$
K_n^1(\tb) = \frac{1}{n+1} \sum_{j=0}^n D_j^\sH(\tb) = \frac{1}{n+1} \Theta_{n+1}(\tb). 
$$

For $d=1$, $\tb = (t,-t)$, and $K_n^1$ is a dilation of the classical Fej\`er kernel, 
which is nonnegative,
$$
   K_n^1(t, -t) = \frac{1}{n+1} \left (\frac{\sin (n+1) \pi t}{\sin \pi t}\right)^2.
$$
For $d =2$, the Ces\`aro $(C,2)$ means of the hexagonal Fourier series are shown to be
nonnegative in \cite{X10} and, more precisely, they satisfy
$$
  \binom{n+2}{2} K_n^2(\tb) = \frac{1}{16} \frac{A_n^2(\tb) + B_n^2(\tb)}{\sin^2 \pi t_1
  \sin^2 \pi t_2\sin^2 \pi t_3},
$$
where $\tb = (t_1,t_2,t_3)$ with $t_1+t_2+t_3=0$ and 
\begin{align*}
 A_n(\tb) = \cos \frac{n \pi(t_3-t_2)}3 \sin (n+2)\pi t_1 
 \,& + \cos \frac{n \pi(t_1-t_3)}3 \sin (n+2)\pi t_2 \\
  & +  \cos \frac{n \pi(t_2-t_1)}3 \sin (n+2)\pi t_3 \\ 
 B_n(\tb) =  \sin \frac{n \pi(t_3-t_2)}3 \sin (n+2)\pi t_1 
 \,& + \sin \frac{n \pi(t_1-t_3)}3 \sin (n+2)\pi t_2 \\
  & +  \sin \frac{n \pi(t_2-t_1)}3 \sin (n+2)\pi t_3.
\end{align*}

The positivity is sufficient for guaranteeing that $(C,\delta)$ means of a continuous function $f$ converge to 
$f$ uniformly on the hexagonal domain for $\delta \ge 2$, but the condition is not necessary for convergence. 
It is shown in \cite{X10}
that $(C,1)$ means are uniformly summable. Furthermore, it is conjectured that the convergence holds
for $\delta > 0$. 

\section{Ces\`aro summability}
\setcounter{equation}{0}

We consider Ces\`aro means of the Fourier series of the $\CA_d$ lattice in this section. The 
first subsection shows that $(C,\delta)$ means are not nonnegative for any $\delta$ if $d \ge 3$,
and the second subsection shows that the means are summable if $\delta > 0$. 

\subsection {$(C,\delta)$ means are not nonnegative for $d \ge 3$} As discussed in the 
last section, the kernels of the $(C,d)$ means are nonnegative for $d=1$ and $d=2$, from 
which one may expect this nonnegativity to hold for all $d \ge 3$ as well. It turns out, however,
that the means are not nonnegative beyond $d=1$ and $2$.

\begin{thm}\label{thm:Cesaro2}
For every $d \ge 3$ and $\delta > 0$, there exist $n \ge 0$ and $\tb \in \Omega_d$ such that 
$K_n^\delta (\tb) < 0$. 
\end{thm}

\begin{proof}
We first consider the case $d = 3$. Choose 
$$
\tb^*=\left(\frac{1}{4},\frac{1}{4},
\frac{1}{4},-\frac{3}{4}\right) \in \RR_\sH^4. 
$$
A direct calculation shows that $\Theta_n(\tb_*)$ is periodic with period 4 given by 
$$
\Theta_n(\mathbf t^*)=4(-1)^{n+1} \left[\sin\left(\frac{n \pi}{4}\right)\right]^4,
$$
for $n \in \NN_0$, so that $\Theta_{4n} (\tb^*) = 0$, $\Theta_{4n+1} (\tb^*) = 1$, $\Theta_{4n+2} (\tb^*) = -4$ 
and $\Theta_{4n+3} (\tb^*) = 1$. Define $G_d(r,\tb)$ by 
$$
G_d(r,\mathbf t)=\sum_{n=0}^{\infty}\Theta_{n+1}(\mathbf t)r^n, \qquad 0 \le r < 1.
$$
Evaluated at the point $\tb^*$ given above, we obtain 
$$
G_3(r,\mathbf t^*) = \sum_{n=0}^\infty r^{4n} (1 - 4 r + r^2) 
    =  \frac{1-4r+r^2}{1-r^4},
$$
which is negative whenever $2-\sqrt3 < r < 1$. Now, the generating function of the unnormalized Ces\`aro kernels is
\begin{align} \label{eq:Poisson-Cesaro}
\sum_{n=0}^{\infty}A_n^\delta K_n^\delta(\mathbf t)r^n 
   =\frac{1}{(1-r)^\delta} \sum_{n=0}^{\infty}D_n^\sH(\mathbf t)r^n
=\frac{G_d(r,\mathbf t)}{(1-r)^{\delta-1}}. 
\end{align}
If every \(K_n^\delta(\mathbf t^*)\) were nonnegative, the left side would be nonnegative for $0<r<1$. 
But the right side is negative when \(G_3\) is negative, and the latter holds for $r$ close to 1. This 
proves that, for every fixed $\delta > 0$, at least one kernel $K_n^\delta$ takes a negative value.

The same obstruction extends to all $d> 3$. Define $t_d^*$ by appending $d-3$ zero coordinates 
to the $t^*$ for $d =3$, so that
$$
\tb_d^* =  \left(\frac14,\frac14,\frac14,-\frac{3}4, 0,\ldots,0 \right) \in \RR_\sH^{d+1}.
$$
To emphasize the dependence of $\Theta_m$ on the dimension, we denote 
$\Theta_m^{(d)}(\tb) = \Theta_m(\tb)$ for $\tb \in \RR_\sH^{d+1}$. Since each zero coordinate 
in $\Theta_m^{(d)}$ contributes a limiting factor $m$, 
$$
\Theta_m^{(d)}(\mathbf t_d^*) = m^{d-3} \Theta_m^{(3)}(\mathbf t^*).
$$
Consequently, since $(r \frac{\d}{\d r} +1) r^m = (m+1) r^m$, we obtain 
$$
G_d(r,\mathbf t_d^*) = \sum_{m=0}^\infty (m+1)^{d-3}  \Theta_{m+1}^{(3)}(\mathbf t_*) r^m 
 = \left(r \frac{\d}{\d r} + 1 \right)^{d-3} G_3(r,\mathbf t^*).
$$
To show that $G_d(r,\tb_d^*)$ is not nonnegative on $[0,1]$, we write 
$$
 G_3(r,\mathbf t_*) = -\frac{1}{2(1-r)} + R(r) \quad \hbox{with} \quad  R(r) = \frac{3-4r-r^2}{2(1+r)(1+r^2)}.
$$
Then $R(r)$ is analytic near $r =1$. Let $\fD = r \frac{\d}{\d r} + 1$. For any positive integer $k$, 
$$
\fD (1-r)^{-k} =k(1-r)^{-k-1}+(1-k)(1-r)^{-k},
$$
so each application of $\fD$ raises the highest pole order by one and multiplies its coefficient by the previous 
pole order. Starting from $k =1$, we then obtain 
\[
G_d (r,\tb_d^*) = - \frac{(d-3)!}{2(1-r)^{d-2}} +O \left( (1-r)^{- (d-3)} \right), \quad r \to 1-,
\]
as $\fD^{d-3} R$ remains analytic near 1. It follows readily that $G_d(r, \tb_d^*)$ is negative for all 
$r < 1$  sufficiently close to $1$. Consequently, the $(C,\delta)$ kernel cannot be 
nonnegative on $\Omega_d$ for every $d \ge 3$. 
\end{proof}

It is worth mentioning that the $(C, 2d-1)$ means of $\ell^1$ summability of Fourier series are 
nonnegative for all $d \ge 2$ (\cite{BX}), for which the partial sums have the indices taken over 
the $\ell^1$ ball in $\RR^d$. 

\subsection{Convergence of Ces\`aro means} 
For $d = 2$, the positivity implies the convergence of $(C, \delta)$ means, so that the convergence
holds for $\delta = 2$, and it was further established in \cite{X10} that the convergence holds when 
$\delta = 1$ and $d =2$. Our main result here shows that the convergence of Ces\`aro means of 
Fourier series of the $\CA_d$ lattice holds for $\delta > 0$ and $d \ge 2$. 

\begin{thm} \label{thm:Cesaro1}
For every $\delta  > 0$, the $(C,\delta)$ means $S_n^\delta f$ converge to $f \in L^p(\Omega_d)$ 
in $L^p$ norm for $1 \le p < \infty$ and to $f \in C\big(\overline{\Omega_d}\big)$ in the uniform norm.  
\end{thm} 

\begin{proof}
A standard argument shows that it is sufficient to establish that 
\begin{equation} \label{eq:Kn_bdd}
  \sup_n\|K_n^\delta\|_{L^1(\Omega_d)} \le c_{d,\delta} < \infty, \quad \delta > 0.
\end{equation}
Indeed, this inequality shows that the Ces\`aro means are bounded in the uniform norm and the 
$L^1$ norm on $\Omega_d$. By Minkowski's inequality and translation invariance, we also obtain 
$$ 
\|S_n^\delta f\|_{L^p(\Omega_d)} \le \|K_n^\delta\|_{L^1(\Omega_d)}\|f\|_{L^p(\Omega_d)} \le c_{d,\delta}\, \|f\|_{L^p(\Omega_d)}.
$$
Thus the Ces\`aro operators are uniformly bounded on every $L^p(\Omega_d)$. Finally, the Ces\`aro operators converge on every trigonometric polynomial, so that we can conclude that $S_n^\delta f$ converges to $f$ in $L^p(\Omega_d)$ for $1 \le p < \infty$ and in $C(\Omega_d)$ with uniform norm for all $\delta > 0$. 

To establish \eqref{eq:Kn_bdd}, we write $K_n^\delta$ given in \eqref{eq:CesarK} and use \eqref{eq:Dn=T-T}
to obtain 
\begin{align*}
A_n^\delta K_n^\delta \, & = \sum_{j=0}^n A_{n-j}^{\delta -1} (\Theta_{j+1} - \Theta_j) 
   = \Theta_{n+1} + \sum_{m=1}^n (A_{m}^{\delta-1} - A_{m-1}^{\delta-1}) \Theta_{n-m+1} \\
 &  = A_n^{\delta-1} \Theta_{n+1} +\sum_{m=1}^n \left (A_{m-1}^{\delta-1} - A_m^{\delta-1} \right) 
\big(\Theta_{n+1} - \Theta_{n-m+1}\big). 
\end{align*}
If the Ces\`aro $(C, \delta)$ means converge, then $(C,\delta')$ converges for all $\delta' > \delta$. 
Hence, we only need to consider the case $0 < \delta < 1$. Using the inequalities 
$$
  A_n^{\delta-1} \le c_\delta (n+1)^{\delta-1} \quad \hbox{and} \quad 
0 \le  A_{m-1}^{\delta-1}- A_m^{\delta-1} \le c_\delta\, m^{\delta-2},
$$
we obtain 
\begin{align*}
A_n^\delta\|K_n^\delta\|_{L^1(\Omega_d)}  \le c (n+1)^{\delta - 1} \|\Theta_{n+1}\|_{L^1(\Omega_d)}
 + \sum_{m =1}^{n} m^{\delta-2} \|\Theta_{n+1}- \Theta_{n-m+1}\|_{L^1(\Omega_d)}. 
\end{align*}
We need to estimate the $L^1$ norm of $\Theta_n$ and $\Theta_{n+1} - \Theta_{n+1-m}$. The 
result is given in the technical Lemma \ref{lem:2.2} below. Here we assume the lemma and complete
the proof of \eqref{eq:Kn_bdd}. Choosing $\a$ to satisfiy $1-\delta < \a < 1$ and applying the lemma 
with this $\a$ on $\Theta_{n+1} - \Theta_{n+1-m}$, we obtain 
\begin{align*}
A_n^\delta\|K_n^\delta\|_{L^1(\Omega_d)} & \le c (n+1)^{\delta}
 + \sum_{m =1}^{n} m^{\a + \delta-2} (n+1)^{1-\a}  \le c (n+1)^\delta  
\end{align*}
since $\a + \delta > 1$, which proves \eqref{eq:Kn_bdd} since $A_n^\delta \sim (n+1)^\delta$.
\end{proof}

It remains to prove Lemma \ref{lem:2.2}, which relies on a lemma on the norm of product functions on
$\RR_\sH^{d+1}$. Let $\|\cdot\|_p$ denote the standard norm of $L^p(\RR)$ for $1 \le p < \infty$, 
and let $\|\cdot\|_\infty $ denote the uniform norm on $\RR$. 

\begin{lem} \label{lem:F*F}
Let $F_j : \RR \mapsto [0, \infty)$ measurable with $F_j \in L^{p_j} (\RR)$. If $1\le p_j \le\infty$ and
\[
\sum_{j=1}^{d+1}\frac1{p_j}=d,
\]
then 
$$
 \int_{\RR_{\sH}^{d+1}} \prod_{j=1}^{d+1} F_j(t_j) \d \nu(\tb) \le 
       \prod_{j=1}^{d+1} \|F_j\|_{p_j}. 
$$
\end{lem}

\begin{proof}
Since $\tb \in \RR_\sH^{d+1}$ satisfies $t_1+\cdots+t_{d+1} = 0$, making a change of variables 
$t_{d+1} = - t_1-\cdots - t_{d}$, we obtain 
\begin{align*}
  I_{d+1}  := &   \int_{\RR_{\sH}^{d+1}} \prod_{j=1}^{d+1} F_j(t_j) \d \nu(\tb)
   = \int_{\RR^d} \prod_{j=1}^d F_j(t_j) F_{d+1} (-t_1-\cdots - t_d) \d t_1\cdots d t_d \\
   = &  \int_{\RR^{d-1}} \prod_{j=1}^{d-1} F_j(t_j) (F_d*F_{d+1} )(-t_1-\cdots - t_{d-1} ) \d t_1\cdots d t_{d-1} \\
    =  &  \cdots = (F_1 * \cdots * F_{d+1} )(0). 
\end{align*}
Applying the standard Young's inequality
$$
   \|f*g\|_r \le \|f\|_p \| g\|_q \quad \hbox{with} \quad \frac{1}{p}+\frac{1}{q} - \frac{1}{r} = 1, 
   \quad 1 \le p, q, r \le \infty,
$$
iteratively, we obtain 
\begin{align*}
  I_{d+1} \, & = \int_{\RR} (F_1*\ldots * F_d)(s) F_{d+1}(-s) \d s \\
   \,&  \le \|F_1*\ldots * F_d \|_{r_d} \|F_{d+1}\|_{p_{d+1}} 
      \le  \prod_{j=1}^{d+1} \|F_j\|_{p_1},
\end{align*} 
where $1/r_d = 1- 1/p_{d+1}$, under the condition $\sum_{j=1}^{d+1} 1/p_j = d$. 
\end{proof}

We are now ready to prove the lemma that is used in the proof of Theorem \ref{thm:Cesaro1}. 

\begin{lem}\label{lem:2.2}
For every $n \ge 1$, 
\begin{equation}\label{eq:ThetaL1B}
   c_d'\, n \le \| \Theta_n\|_{L^1(\Omega_d)} \le c_d \, n. 
\end{equation} 
Moreover, for every $0 < \a <1$ and $0 \le m \le n$, 
\begin{equation}\label{eq:ThetaL1}
   \| \Theta_n - \Theta_m\|_{L^1(\Omega_d)} \le c_{d,\a} (n-m)^\a n^{1-\a}. 
\end{equation}
\end{lem} 

\begin{proof}
For $n \in \NN$ and $t \in \RR$, define $\psi_0 \equiv 0$ and, for $n \ge 1$, 
\begin{equation*} 
   \psi_n(t): = \min\{n, |t|^{-1} \}, \quad t \ne 0, \quad\hbox{and}\quad \psi_n(0) = n. 
\end{equation*}
For $\tb \in \Omega_d$, the conditions defining $\Omega_d$ imply 
$$
\max_\ell t_\ell-\min_\ell t_\ell\le1, \qquad \sum_{\ell=1}^{d+1}t_\ell=0.
$$
If $M=\max_\ell t_\ell$, then $\min_\ell t_\ell \ge M-1$, so that all other coordinates are at least $M-1$. 
Thus, it follows that 
$$
0=\sum_\ell t_\ell\ge M+d(M-1),
$$ 
which shows $M\le d/(d+1)$. If $m = \min_\ell t_\ell$, then a similar consideration shows 
$m \ge - d/(d+1)$. Together, we obtain 
$$
 |t_\ell|\le\frac{d}{d+1}<1, \qquad \tb = (t_1,\ldots, t_{d+1}) \in\Omega_d.
$$
Consequently, for $\tb \in \Omega_d$ and $1 \le \ell \le d+1$, 
$$
|\sin(\pi t_\ell)|\ge c_d|t_\ell|, \qquad
c_d=\frac{d+1}{d}\sin\frac{\pi}{d+1}>0.
$$
Thus, the only zeros of the denominator occur on the hyperplanes $t_\ell=0$, $1 \le \ell \le d+1$. 
Using the elementary inequality $|\sin(nt)/ \sin t | \le n$, we obtain 
\begin{equation} \label{eq:ineq1}
  \left| \frac{\sin(n \pi t)}{\sin (\pi t)}\right| \le c\, \psi_n(t), \qquad |t| \le \frac{d}{d+1}.
\end{equation}
Furthermore, using the elementary inequality $|\sin(nt)/ \sin t | \le n$ and
the identity $\sin \t- \sin \phi = 2 \sin \frac{\t-\phi}{2} \cos \frac{\t+\phi}{2}$, we obtain 
\begin{equation} \label{eq:ineq2}
   \left| \frac{\sin(n \pi t)- \sin (m \pi t)}{\sin (\pi t)}\right| \le c_d \psi_{n-m}(t),  \qquad |t| \le \frac{d}{d+1}.
\end{equation}

Applying \eqref{eq:ineq1} and enlarging the integral domain from $\Omega_d$ to $\RR_H^{d+1}$, we obtain
\begin{align*}
 \|\Theta_n\|_{L^1(\Omega_d)} \, & =  \int_{\Omega_d}  \left|\Theta_{n}(\tb)\right| d\nu(\tb)
  \le c_d \int_{\Omega_d} \prod_{j =1}^{d+1}  \psi_n(t_j)\,d\nu(\tb) \\
 & \le c_d \int_{\RR_H^{d+1}} \prod_{j =1}^{d+1}  \psi_n(t_j)\,d\nu(\tb)   
    \le c_d \|\psi_n\|_p^{d+1} \le c_{d}\, n
\end{align*}
where the third inequality follows from applying Lemma \ref{lem:F*F} with $F_j(t_j) = \psi_n(t_j)$ and 
$p_j =  p= \frac{d+1}{d}$ for $1 \le j \le d+1$, and the last inequality follows from, by the definition  
of $\psi_n$, that for $p > 1$, 
\begin{equation} \label{eq:norm_psi}
  \|\psi_n\|_p^p  = \int_{|t| \le n^{-1}} n^p  \d t +  \int_{|t| \ge n^{-1}} |t|^{-p} \d t = 2 n ^{p-1}\left(1+\frac1{p-1}\right)
   \sim n^{p-1}. 
\end{equation}
The above estimate is sharp. Indeed, choosing 
$$
\Omega \cap\{\max_j |t_j| \le \ve /n\}
$$
with a fixed sufficiently small $\ve > 0$, which has measure comparable to $n^{-d}$ and on which 
$\frac{\sin (n \pi t_j)}{\sin (\pi t_j)} \ge c n$ for each $j$, we obtain 
$$
\|\Theta_n\|_{L^1(\Omega)} \ge c_d \, n^{d+1} n^{-d}= c_d\, n. 
$$
This completes the proof of \eqref{eq:ThetaL1B}. 

To prove \eqref{eq:ThetaL1}, we assume $1 \le m < n$, as the cases $m=0$ and $m = n$ follow
immediately, and write 
\begin{align*}
 \Theta_{n} (\tb) - \Theta_{m} (\tb) =\,&  \sum_{i=1}^{d+1}\left(\frac{\sin(n \pi t_i) }{\sin (\pi t_i)}-
  \frac{\sin (m \pi t_i)}{\sin(\pi t_{i})} \right) \prod_{j < i} \frac{\sin (m \pi t_j)}{\sin(\pi t_j)} 
  \prod_{j > i} \frac{\sin(n \pi t_j) }{\sin(\pi t_j)}.
\end{align*}
On $\Omega_d$, \eqref{eq:ineq1} and \eqref{eq:ineq2}, together with $\psi_m \le \psi_n$ imply 
$$
   \big| \Theta_n(\tb) - \Theta_m(\tb) \big| \le c_{d} \sum_{i=1}^{d+1} \psi_{n-m}(t_i)
    \prod_{\substack{j=1 \\ j \ne i}}^{d+1} \psi_n(t_j).
$$
The right-hand side is nonnegative; integrating the inequality and enlarging the integral domain, 
we obtain
\begin{align*}
 \|\Theta_n - \Theta_m\|_{L^1(\Omega_d)}
    \le c_d  \sum_{i=1}^{d+1} \int_{\RR_\sH^{d+1}}  \psi_{n-m}(t_i)
        \prod_{\substack{j=1 \\ j \ne i}}^{d+1} \psi_n(t_j) \d \nu(\tb).
\end{align*}
By symmetry, it is sufficient to estimate the term $i = d+1$. For $0 < \a < 1$, 
take 
$$
   p_1 =\cdots = p_d = \frac{d}{\a +d-1}, \qquad p_{d+1} = \frac{1}{1-\a}.
$$
These exponents are greater than one, and their reciprocal sum is $d$.
We then obtain by Lemma \ref{lem:F*F} with $F_j = \psi_{m}$, $1 \le j \le d$, and $F_{d+1} = \psi_{n-m}$,
\begin{align*}
  \int_{\RR_\sH^{d+1}} \psi_{n-m}(t_{d+1}) \prod_{j=1}^d \psi_n(t_j) d \nu(\tb)
 & \le  \|\psi_{n-m}\|_{\f1{1-\a}} \left \|\psi_n\right\|_{\frac{d}{\a+d-1}}^d \\
  & \le c_d (n-m)^\a m^{1-\a},
\end{align*}
where the second inequality follows from \eqref{eq:norm_psi}. Summing over the $d+ 1$ terms proves
\eqref{eq:ThetaL1} and completes the proof. 
\end{proof}




\section{Abel summability and Poisson kernel}
\setcounter{equation}{0}

We study Abel summability defined by the Poisson integral $f *_\sH P_d(r)$ in 
\eqref{eq:PossionInt} in the first subsection, and derive a closed-form formula
for the Poisson kernel $P_d(r; \cdot)$ in the second subsection. 

\subsection{Abel summability} 

For $d =2$, the Abel summability was established in \cite{X10}, using the representation
of the Poisson kernel \eqref{eq:d2Poisson}. We extend the result to all $d \ge 3$
with a simpler proof. 

\begin{thm}
Let $f \in L^p(\Omega_d)$, $1\le p < \infty$ and $f\in C(\Omega_d)$ if $p = \infty$. Then
$$
  \lim_{r \to 1-} \|\CP_{r,d} f - f\|_{L^p(\Omega_d)} = 0, \quad 1 \le p \le \infty. 
$$
\end{thm}

\begin{proof}
This follows immediately from \eqref{eq:ThetaL1B}. Indeed, using \eqref{eq:Possion_ker}, 
we obtain 
\begin{align*}
\|P_d(r; \cdot) \|_1   \le (1-r)^2\sum_{n=0}^{\infty} r^n\|\Theta_{n+1}\|_{L^1(\Omega)} 
   \le c_d (1-r)^2 \sum_{n=0}^{\infty}(n+1) r^n  
    = c_d.
\end{align*}
Thus, $ \sup_{0\le r<1}\|\CP_{r,d} \|_p <\infty$ for $p =1$ and $p = \infty$, and hence for 
all $1 \le p \le \infty$. It follows that 
$$
\|\CP_{r,d} f\|_p \le c_d \|f\|_p, \qquad 1 \le p \le \infty. 
$$
Applying the Poisson integral on $\phi_\jb$, we obtain 
$$
\CP_{r,d} \phi_\jb = r^{\ell(\jb)} \phi_\jb, \qquad \ell(\jb) = \frac{\max_i j_i - \min_i j_i}{d+1}, \qquad \jb \in \HH, 
$$
it follows readily that $\CP_{r,d} T \rightarrow T$ as $r \to 1-$ for every trigonometric polynomial $T$. 
Consequently, the boundedness of the operator implies that $\|\CP_{r,d} f - f \|_p \to 0$ as 
$r \to 1-$ by the standard density argument. 
\end{proof}

For $d =2$, the Poisson kernel $P_d(r)$ for the hexagonal series is nonnegative by
\eqref{eq:d2Poisson}. It is, however, not nonnegative for $d \ge 3$.

\begin{thm} 
For $d \ge 3$, the Poisson integral is not a nonnegative operator. 
\end{thm}

\begin{proof}
The Poisson kernel satisfies, by \eqref{eq:Poisson-Cesaro} and \eqref{eq:Possion_ker},  
$$
   P_d(r; \tb) = (1-r)\sum_{n=0}^{\infty}D_n^\sH(\tb)r^n = (1-r)^2 G_d (r; \tb).
$$
Since $G_d(r,\tb^*)$ is negative for all $r < 1$ sufficiently close to 1, as shown in the proof
 of Theorem \ref{thm:Cesaro2}, the Poisson kernel $P_d(r; \tb)$  is not nonnegative for
 all $\tb \in \Omega_d$. . 
\end{proof} 

\subsection{Representation of the Poisson kernel}
For $d =2$, a neat representation of the Poisson kernel $P_2(r; \tb)$ is given in terms of 
$$
q(r; \t)= 1- 2 r \cos \t + r^2 
$$ 
as seen in \eqref{eq:d2Poisson}, which is derived by using the relation
\begin{equation} \label{d=3_trig}
4 \sin t_1 \sin t_2 \sin t_3 = - \sin(2 t_1) - \sin (2 t_2) - \sin (2 t_3)
\end{equation}
that follows from $t_1+t_2+t_3 = 0$, and the identity 
$$
  \sum_{n=0}^\infty \frac{\sin( (n+1) \t)} {\sin \t}  r^n =  \frac1{1 -  2 r \cos \t + r^2}.
$$

In this section, we derive such a formula for $d \ge 3$, which is far more complicated and
involves the symmetric group $\CS_{d+1}$ of $d+1$ elements. 

For $\s \in \SS_{d+1}$ and $\tb \in \RR_H^{d+1}$, we define variables 
$$
   \sT_{\s,\ell} = 2 \pi \sum_{j=1}^\ell t_{\s_j} \quad 1 \le \ell \le d, \quad \hbox{and} \quad \sT_\s = (\sT_{\s,1},
    \ldots, \sT_{\s,d}). 
$$
Moreover, for each permutation $\tau = (\tau_1,\ldots, \tau_{d+1}) \in \CS_{d+1}$, define its descent set
$$
   \sD_\tau = \{\ell \in \{1, \ldots, d\}: \tau_\ell > \tau_{\ell+1}\}. 
$$

\begin{thm} 
The Poisson kernel satisfies, for $d \ge 2$,  $\tb \in \RR_\sH^{d+1}$ and $0 \le r < 1$,
\begin{equation}\label{eq:Pd_d}
P_d(r; \tb) = \frac2{(d+1)!} \sum_{\substack{\sigma\in \CS_{d+1}\\\sigma_1<\sigma_{d+1}}}
 \frac{\operatorname{Re}\left [ E_d\big(r \e^{\i \sT_{\sigma,1}},\ldots,r \e^{\i \sT_{\sigma,d}}\big)
    \prod_{j=1}^{d}(1-r\e^{-\i \sT_{\sigma,j}})\right ]}
 {\displaystyle\prod_{j=1}^{d} q(r;\sT_{\sigma,j})},
\end{equation}
where 
\begin{equation}\label{eq:Ed}
E_d(z_1,\ldots,z_{d}) = \sum_{\tau\in \CS_{d+1}} \prod_{j\in \sD_\tau} z_j.
\end{equation}
Furthermore, when $d$ is odd, 
\begin{equation}\label{eq:Pd_odd}
P_d (r; \tb) = 2 \frac{1-r^2}{(d+1)!} \sum_{\substack{\sigma\in \CS_{d+1}\\\sigma_1<\sigma_{d+1}}}\frac{R_d(r; \sT_\sigma)}
  {\displaystyle\prod_{j=1}^{d} q(r;\sT_{\sigma,j})},
\end{equation}
where 
\[
R_d(r; \sT_\s):= \frac{1}{1-r^2} \operatorname{Re} \bigg[
E_d\left (r \e^{\i \sT_{\s,1}},\ldots,r \e^{\i \sT_{\s,d}}\right) \prod_{j=1}^{d}(1-r \e^{-\i \sT_{\s,j}})
\bigg]
\]
is a polynomial in $r$, with trigonometric-polynomial coefficients.  
\end{thm}

\begin{proof}
For $\tb \in \RR_H^{d+1}$, using the expansion 
$$
  \frac{\sin(n+1) \pi t}{\sin \pi t} = \sum_{k=0}^n \e^{\i \pi (n-2k) t},
$$
we obtain immediately, since $t_1+\cdots t_{d+1} = 0$, that 
$$
  \Theta_{n+1} (\tb) = \sum_{k_1 =0 }^n \cdots \sum_{k_{d+1} =0 }^n  \e^{\i n \sum_{j=1}^{d+1} t_j}
   \e^{-2 \i \sum_{j=1}^{d+1} k_j t_j} 
     = \sum_{k_1 =0 }^n \cdots \sum_{k_{d+1} =0 }^n \e^{-2 \i \kb\cdot \tb}. 
$$
For a fixed $\kb \in \NN_0^{d+1}$, the constraints $ 0 \le k_j \le n$ for $j =1,\ldots, d+1$ are equivalent
to $n \ge \|\kb\|_\infty: = \max \{k_j: 1 \le j \le d+1\}$. Hence, reversing the order of summation, we obtain 
\begin{align}\label{eq:PdA}
P_d(r; \tb) \,& = (1-r)^2 \sum_{n=0}^\infty \sum_{k_1 =0 }^n \cdots \sum_{k_{d+1} =0 }^n 
   \e^{-2 \pi \i \sum_{j=1}^{d+1} k_j t_j} r^n \\
   & =  (1-r)^2 \sum_{\kb \in \NN_0^{d+1}} \e^{-2 \pi \i \kb\cdot \tb} \sum_{n= \|\kb\|_\infty}^\infty r^n
   = (1-r) \sum_{\kb \in \NN_0^{d+1}} r^{\|\kb\|_\infty}  \e^{-2 \pi \i \kb\cdot \tb} \notag 
\end{align}
by summing up the geometric series. Making a change of summation indices by setting
$$
   \kb = \jb + h {\mathbf 1} \quad \hbox{with} \quad  h = \min\kb = \min\{k_j: 1 \le j \le d+1\}, \quad
       {\mathbf 1} = (1,\ldots,1), 
$$
then $\kb \cdot \tb = \jb \cdot \tb$ for $\tb \in \RR_H^{d+1}$ and $\min \jb = 0$, so that 
\begin{align}\label{eq:PdB}
  P_d(r; \tb) 
  & = (1-r) \sum_{\substack{\jb \in \NN_0^{d+1} \\ \min\jb =0}} \sum_{h= 0}^\infty r^{ \|\jb\|_\infty+ h} 
   \e^{-2 \i \jb\cdot \tb} 
    =    \sum_{\substack{\jb \in \NN_0^{d+1} \\ \min\jb =0}}  r^{ \|\jb\|_\infty}  \e^{-2 \pi \i \jb\cdot \tb}. 
\end{align}

To continue, we sort the coordinates of $\jb \in \NN_0^{d+1}$ in nondecreasing order, with $\min \jb =0 $, 
and permute the coordinates to write 
$$
        0 = j_{\s_1} \le j_{\s_2} \le \ldots \le j_{\s_{d+1}},
$$
where we follow the tie-breaking order: if two or more elements are equal, we place their indices in 
increasing order. More formally, we sort the pairs $(j_\ell, \ell)$ lexicographically: first by values of $j_\ell$, 
then by index $\ell$. 
As an example, if $\jb = (2,0,1,0)$, then $\s = (2, 4, 3,1)$. Because the indices are distinct, the tie-breaking 
order determines a unique permutation $\s =(\s_1,\ldots, \s_{d+1}) \in \CS_{d+1}$. 
Recall $\sD_\s = \{\ell: \sigma_\ell > \s_{\ell+1}\}$. 
If $\ell \in \sD_\s$, the two adjacent elements cannot be equal by our tie-breaking rule, so that 
$$
    j_{\s_\ell} <  j_{\s_{\ell+1}}  \quad \hbox{for} \quad \ell \in \sD_\s. 
$$
Let $g_\ell = j_{\s_{\ell+1}} - j_{\s_\ell}$ for $\ell =1,\ldots, d$ and let $\delta_{\s, \ell}$ be defined by 
$$
   \delta_{\s,\ell} = \mathbf{1}_{\{\ell \in \sD_\s\}} = \begin{cases} 1, & \ell \in \sD_\s, \quad 
         {\hbox{equivalently $\s_\ell > \s_{\ell+1}$}}, \\
     0, & \ell \notin \sD_\s,  \quad {\hbox{equivalently $\s_\ell <  \s_{\ell+1}$}}. \end{cases}
$$
Then $g_\ell \in \NN_0$. Moreover, if $\s_\ell < \s_{\ell+1}$, equal values of elements in $\jb$ are allowed, so $g_\ell  \ge 0 
 =\delta_{\sigma,\ell}$; whereas if $\s_\ell>\s_{\ell+1}$, equal values are not allowed as equals are ordered 
 by increasing 
index, so that $j_{\s_{\ell+1}} > j_{\s_\ell}$ and $g_\ell \ge 1 = \delta_{\s,\ell}$. Consequently, 
$$
   g_\ell \ge  \delta_{\s, \ell} = \begin{cases} 1, & \s_\ell > \s_{\ell+1} \\0, & \s_\ell < \s_{\ell+1}\end{cases}.
$$
Conversely, writing $\jb$ in terms of $g_\ell$, we obtain 
$$
  j_{\s_1} = 0, \quad j_{\s_\ell} = \sum_{i=1}^{\ell -1} g_i, \quad 2 \le \ell \le d+1.
$$
In particular, it follows that the largest element of $\jb$ is 
$$
    \|\jb\|_\infty = \max_\ell j_\ell = j_{\s_{d+1}} = \sum_{i=1}^d g_i,
$$
and, for $\tb \in \RR_H^{d+1}$ with $\sum_{i=1}^{d+1} t_i = 0$,  
\begin{align*}
  \jb \cdot \tb = \sum_{\ell=1}^{d+1} j_{\s_\ell}  t_{\s_\ell} = \sum_{\ell=2}^{d+1} \left( \sum_{i=1}^{\ell -1} g_i\right) t_{\s_\ell}  
     = \sum_{i=1}^d g_i \sum_{\ell= i+1}^{d+1}  t_{\s_\ell} = - \sum_{i=1}^{d} g_i \sum_{\ell= 1}^{i}  t_{\s_\ell},
\end{align*}
which shows, by the definition of $\sT_{\s, i}$, that $-2 \jb \cdot \tb =  \sum_{i=1}^{d} g_i \sT_{\s, i}$, so that
$$
  r^{\|\jb\|_\infty} \e^{-2 \pi \jb \cdot \tb} = \prod_{i=1}^d  r^{g_i} \e^{\i g_i \sT_{\s, i} } =  \prod_{i=1}^d  \left(r \e^{\i \sT_{\s, i}}\right)^{g_i}. 
$$ 
Consequently, by \eqref{eq:PdB}, we obtain
\begin{align}\label{eq:PdC}
  P_d(r; \tb)\, & = \sum_{\s \in \CS_{d+1}} \sum_{g_1 = \delta_{\s,1}}^\infty \cdots  
      \sum_{g_d = \delta_{\s,d}}^\infty  \prod_{i=1}^d  \left(r \e^{\i \sT_{\s, i}}\right)^{g_i} \\
      & = \sum_{\s \in \CS_{d+1}} \prod_{i=1}^d \sum_{g_i = \delta_{\s,i}}^\infty   \left(r \e^{\i \sT_{\s, i}}\right)^{g_i}
        = \sum_{\s \in \CS_{d+1}} \prod_{i=1}^d \frac{ (r \e^{\i \sT_{\s, i}})^{\delta_{\s,i}}} {1-r \e^{\i \sT_{\s, i}}}. \notag
\end{align}
Since $\delta_{\s,i} = \mathbf{1}_{i \in \sD_\s}$, it follows readily that 
$$
 \sum_{i=1}^d \delta_{\s,i}= |\sD_\s| \qquad \hbox{and}\quad
     \sum_{i=1}^d \delta_{\s,i} \sT_{\s,i} = \sum_{i \in \sD_\s} \sT_{\s,i},
$$
so that we obtain
$$
\prod_{i=1}^d  (r \e^{\i \sT_{\s, i}})^{\delta_{\s,i}}
 = \prod_{i=1}^d  r^{\delta_{\s,i}} \e^{\i \sT_{\s, i}\delta_{\s,i}} = r^{|\sD_\s|} \e^{\i  \sum_{i \in \sD_\s} \sT_{\s,i}}.
$$
Substituting this into \eqref{eq:PdC} proves 
\begin{equation}\label{eq:Pd1}
P_d(r; \tb) =
\sum_{\sigma\in S_{d+1}} \frac{ r^{|\sD_\sigma|} 
 \exp\!\left(i\sum_{j\in D_\sigma} \sT_{\sigma,j}\right)}
{\displaystyle\prod_{j=1}^{d}(1-re^{i \sT_{\sigma,j}})}.
\end{equation}

To make it more explicit, we first extend the identity \eqref{eq:Pd1} by replacing the natural order
$1< 2< \cdots < d+1$ with an order defined on the coordinate indices of a permutation $\rho = (\rho_1,\ldots, \rho_{d+1})$,
$$
\rho_1\prec_\rho\rho_2\prec_\rho\cdots\prec_\rho\rho_{d+1},
$$
where the order $\prec_\rho$ is defined by 
$$
i\prec_\rho j \quad\Longleftrightarrow\quad \rho^{-1}(i)<\rho^{-1}(j).
$$
With respect to this order, we define, for a fixed $\sigma \in \CS_{d+1}$,  
$$
\sD_\rho(\sigma)
=\{j: \rho^{-1}(\sigma_j)>  \rho^{-1} (\sigma_{j+1})\}.
$$
With this new order, the proof of \eqref{eq:Pd1} with slight modification leads immediately to the identity
\begin{equation}\label{eq:Pd_rho}
P_d(r; \tb) =
\sum_{\sigma\in S_{d+1}} \frac{ r^{|\sD_\rho(\sigma)|} 
 \exp\!\left(i\sum_{j\in D_\rho(\sigma)} \sT_{\sigma,j}\right)}
{\displaystyle\prod_{j=1}^{d}(1-re^{i \sT_{\sigma,j}})}.
\end{equation}
The denominator depends on $\sigma$, but not on $\rho$.
Fix $\sigma$ and put $z_j=re^{\i \sT_{\sigma,j}}$. The numerator is exactly
$$
r^{| \sD_\rho(\sigma)|} \e^{\i \sum_{j\in D_\rho(\sigma)} \sT_{\sigma,j}} 
= \prod_{j\in \sD_\rho(\sigma)}z_j.
$$
We denote by $\tau =\rho^{-1}\circ\sigma$ the permutation defined by $\tau_j=\rho^{-1}(\sigma_j)$. The 
map $\rho \mapsto \tau$ in \eqref{eq:Pd_rho} is a bijection, and as $\rho$ runs through all $(d+1)!$ tie-breaking 
orders, $\tau= \bigl(\rho^{-1}(\sigma_1),\ldots, \rho^{-1} (\sigma_{d+1})\bigr)$ runs through every permutation in 
$S_{d+1}$, exactly once. Furthermore, 
$
D_\rho(\sigma)=D_\tau.
$
Therefore, taking the average of the numerator over $\rho \in \CS_{d+1}$ we obtain 
\begin{align*}
\frac1{(d+1)!}\sum_{\rho\in \CS_{d+1}}  r^{|\sD_\rho(\sigma)|}
 \e^{ \i\sum_{j\in D_\rho(\sigma)} \sT_{\sigma,j}} 
& = \frac1{(d+1)!}\sum_{\tau\in \CS_{d+1}} \prod_{j\in \sD_\tau} z_j 
 =\frac1{(d+1)!} E_d(z_1,\ldots,z_{d}).
\end{align*}
Hence, taking the average over \eqref{eq:Pd_rho} and then taking real parts gives
\begin{align} \label{eq:Pd_d2}
P_d(r; \tb)\, & = \frac1{(d+1)!}\sum_{\sigma\in \CS_{d+1}}
\operatorname{Re} \frac{E_d(r \e^{\i \sT_{\sigma,1}},\ldots,r \e^{\i \sT_{\sigma,d}})}
{\displaystyle\prod_{j=1}^{d}(1-r\e^{\i \sT_{\sigma,j}})}  \\
\, & = \frac1{(d+1)!}\sum_{\sigma\in \CS_{d+1}} 
 \frac{M_d(r; \sT_\s)} {\displaystyle\prod_{j=1}^{d} q(r; \sT_{\sigma,j})}, \notag
\end{align}
where, by $q(r; t) = (1-r \e^{\i t})(1-r \e^{- \i t})$, the function $M_d(r; \sT)$ of $\sT = (\sT_1,\ldots, \sT_d)$
is defined by  
$$
M_d (r; \sT) =  \operatorname{Re}\bigg[ E_d\big(r \e^{\i \sT_1},\ldots,r \e^{\i \sT_{d}}\big) 
   \prod_{j=1}^{d} \big(1-r \e^{-\i \sT_j}\big) \bigg]. 
$$
To finish the proof of \eqref{eq:Pd_d}, it remains to show that reversing $\s$ to obtain
$\tau = (\s_{d+1}, \ldots, \s_1)$ gives the same summand. Indeed, by $|\tb| =0$, 
$\sT_{\tau,j} = - \sT_{\s, d+1-j}$, so that reversal changes the list $(\sT_{\sigma,1},\ldots,\sT_{\sigma,d})$ 
to $(-\sT_{\sigma,d},\ldots,-\sT_{\sigma,1})$. Hence, by $q(r; -x) = q(r;x)$, 
$$
\prod_{j=1}^{d}q(r; \sT_{\tau,j}) =\prod_{j=1}^{d}q(r; \sT_{\s,j}).
$$
Moreover, for $\s \in \SS_{d+!}$, define $\beta_j = d+2-\s_{d+2-j}$, $1 \le j \le d+1$. Then
$\sD_\beta = \{d+1-j: j \in \sD_\s\}$. Summing over permutations proves 
$ E_d(z_d, \ldots, z_1) = E_d(z_1,\ldots, z_d)$. Hence, the reversal in $M_d(r; \sT)$ conjugates the 
expression inside the real part, after reordering 
the variables, so that $M_d(r; \sT_{\tau}) = M_d(r; \sT_\s)$. Consequently, we obtain
$$
\frac{M_d(r; \sT_{\tau})}{\prod_jq(r; \sT_{\tau,j})}
= \frac{M_d(r;\sT_\s)}{\prod_jq(r; \sT_{\s,j})}.
$$
Accordingly, applying the reversal in \eqref{eq:Pd_d2} completes the proof of \eqref{eq:Pd_d}. 

To deduce \eqref{eq:Pd_odd} for odd $d$, we define instead $\tau_j = d+2- \s_j$. This is a 
bijection of $\CS_{d+1}$ and satisfies $\sD_\tau = \{1,2,\ldots, d\} \setminus \sD_\s$, since
every comparison $\s_j > \s_{j+1}$ is reersed to $\tau_j < \tau_{j+1}$. 
Consequently, we deduce 
\begin{align*}
 \left( \prod_{k=1}^{d}z_k \right) E_d\big (z_1^{-1},\ldots,z_{d}^{-1}\big )
 & = \sum_{\s \in \CS_{d+1}} \prod_{k=1}^{d}z_k \prod_{j\in \sD_\s}z_j^{-1}\\
 & =\sum_{\s\in \CS_{d+1}}\prod_{j\notin \sD_\s}z_j =\sum_{\s\in \CS_{d+1}} \prod_{j\in D_{\tau}}z_j = E_d(z_1,\ldots, z_d),
\end{align*}
where the last identity follows since the map $\s\mapsto \tau$ is a bijection of $\CS_{d+1}$. 
In particular, we obtain the identity 
$$
E_d\big (r^{-1}\e^{\i \sT_1},\ldots,r^{-1} \e^{\i \sT_d}\big )
 =r^{-d} \ e^{\i \sum_{j=1}^d \sT_j}   E_d\big(r \e^{-\i \sT_1},\ldots,r \e^{-\i \sT_d}\big).
$$
Using this identity and $1-r^{-1}\e^{-\ i \sT_j} =-r^{-1} \ e^{-\i \sT_j}(1-r \e^{\i \sT_j})$, we further obtan 
\begin{align*}
  M_d (1/r, \sT) =  (-1)^d r^{-2d}\operatorname{Re}\!\bigg[ 
  E_d \big(r \e^{-\i \sT_1},\ldots,r \e^{-\i \sT_d}\big) \prod_{j=1}^{d} \big(1-r \e^{\i \sT_j} \big) \bigg]. 
\end{align*}
Since the expression of the real part is the complex conjugate of the expression defining $M_d(r; \sT)$, 
it follows that 
\begin{equation*} 
M_d(r; \sT)=(-1)^d r^{2 d} M_d(1/r; \sT).
\end{equation*}
When $d$ is odd, this identity shows that $M_d$ vanishes at both $r=1$ and $r=-1$, which shows then that 
$$
R_d(r; \sT)=\frac{M_d(r; \sT)}{1-r^2}
$$
is a polynomial in $r$. This completes the proof of \eqref{eq:Pd_odd}. 
\end{proof} 

For $d = 2$, the Poisson kernel given in \eqref{eq:Pd_d} is a sum of three terms. Let 
$$
     q_j = 1-2r \cos(2\pi t_j) +r^2 = q(r; 2 \pi t_j). 
$$
Then \eqref{eq:Pd_d} for $d =2$ becomes the formula 
\begin{equation} \label{eq:P_2}
P_2(r; \tb) =\frac{R_{13}}{q_1q_3} +\frac{R_{12}}{q_1q_2} +\frac{R_{23}}{q_2q_3},
\end{equation}
where, for distinct indices, 
$$
  R_{ij}  = \frac13q_iq_j +r(1+r^2) [\cos(2\pi t_i)+ \cos(2\pi t_j)]-2r^2[1+\cos (2\pi t_k)].
$$
The equation \eqref{eq:P_2} becomes \eqref{eq:d2Poisson} by using 
 $\cos(\t_1- \t_3) = 2 \cos \t_1 \cos \t_3 - \cos \t_2$ and 
$\cos \t_1^2+\cos \t_2^2+ \cos \t_3^2- 2\cos \t_1 \cos \t_2 \cos \t_3=1$, both of which follow from the
homogeneous coordinates $\t_1+ \t_2+ \t_3=0$ with $\t_j = 2\pi t_j$. 

\medskip
For $d = 3$, $|\SS_4| = 24$, the Poisson kernel given in \eqref{eq:Pd_odd} is a sum of 12 terms. Let us
introduce the notation
$$
 q_i =q (r;2 \pi t_i),\qquad q_{ij} = q(r;2\pi (t_i+t_j)).
$$
Since $t_1+t_2+t_3+t_4 =0$, we have $q_{12}=q_{34}$, $q_{13}=q_{24}$, and $q_{14}=q_{23}$. For 
distinct indices $i,j,k,l$, put 
\begin{align*}
R_{ijkl}={}&3q_iq_l+2q_{ij}(q_i+q_l) -6(1+r^2)(q_i+q_l+q_{ij})\\
&+6r(q_j+q_k+q_{il}) +6(1-r)^2(2r^2+r+2).
\end{align*}
Then the kernel $P_3(r; \tb)$ on the rhombic dodecahedron, given in \eqref{eq:Pd_odd}, becomes 
\begin{align*}
P_3(r; \tb) = \frac{1-r^2}{12}\Bigg[&
\frac{R_{1234}}{q_1q_{12}q_4}
+\frac{R_{1243}}{q_1q_{12}q_3}
+\frac{R_{2134}}{q_2q_{12}q_4}
+\frac{R_{2143}}{q_2q_{12}q_3}\\[2pt]
&+\frac{R_{1324}}{q_1q_{13}q_4}
+\frac{R_{1342}}{q_1q_{13}q_2}
+\frac{R_{3124}}{q_3q_{13}q_4}
+\frac{R_{3142}}{q_3q_{13}q_2}\\[2pt]
&+\frac{R_{1423}}{q_1q_{14}q_3}
+\frac{R_{1432}}{q_1q_{14}q_2}
+\frac{R_{4123}}{q_4q_{14}q_3}
+\frac{R_{4132}}{q_4q_{14}q_2}
\Bigg].
\end{align*}
Each of the twelve summands can be expanded, with some numerators canceling against 
the denominator. For example,
\begin{align*}
\frac{R_{1234}}{q_1q_{12}q_4} \, & = \frac{3}{q_{12}} + \frac{2}{q_1}+\frac{2}{q_4} 
 - 6 (1+r^2) \left( \frac{1}{q_1 q_{12}} +  \frac{1}{q_4 q_{12}}+ \frac{1}{q_1 q_4}\right) \\
  & + 6 r \frac{q_2+q_3+q_{14}}{q_1q_{12}q_4} + 6(1-r)^2(2r^2+r+2) \frac{1}{q_1q_{12}q_4},
\end{align*}
but not all terms cancel. The residual term involving $q_2 + q_3 + q_{14}$ does not cancel completely

\medskip

\medskip
\noindent 
{\bf AI Acknowledgement}. ChatGPT was used to assist in generating arguments and completing 
work on the author's early draft. The manuscript was written by the author and proofread by AI. 
All mathematical arguments and proofs were verified and finalized by the author.

\end{document}